\documentclass[11pt,a4]{article}
\usepackage{latexsym}
\usepackage{amsmath}
\usepackage{amssymb}
\usepackage{amsthm}
\usepackage{amscd}
\usepackage{color}
\usepackage{comment}
\definecolor{red}{rgb}{0.7,0,0}

\numberwithin{equation}{section}

\newtheorem{theorem}{Theorem}[section]
\newtheorem{lemma}[theorem]{Lemma}

\newtheorem{conjecture}[theorem]{Conjecture}

\theoremstyle{definition}
\newtheorem{definition}[theorem]{Definition}

\theoremstyle{remark}

\allowdisplaybreaks

\begin{document}

\title{A counterexample to a conjecture of T.~P. Hyt\"{o}nen, K. Li and T. Oikari on iterated commutators}

\author{Daiki Takesako\footnote{Address: Department of Mathematics, Graduate School of Science and Engineering, Chuo University, 1-13-27, Bunkyo-ku, 112-8551, Tokyo, Japan. e-mail: takesako.math@gmail.com, ORCID ID: 0009-0005-5310-4967}}

\date{}

\maketitle

\begin{abstract}
In this paper, we give a counterexample for a conjecture of T.~P. Hyt\"{o}nen, K. Li and T. Oikari concerning the $L^2$-boundedness of iterated commutators of the Hilbert transform \cite[Conjecture 4.11]{HLO}. As a conclusion we show that $L^2$-boundedness of the iterated commutators cannot be characterized with the joint oscillation conditions involving Young functions proposed by them.
\end{abstract}


{\bf 2020 Classification} 	42B20

\section{Introduction}
The aim of this paper is to give a counterexample to \cite[Conjecture 4.11]{HLO}. In \cite{HLO}, they gave a necessary condition and a sufficient condition for the $L^2$-boundedness of iterated commutators $[M_a,[M_b,T]]$. Here, for two operators $A,B$, $[A,B]=AB-BA$ and $M_a$ is the multiplication operator by the function $a$, that is $M_af(x)=a(x)f(x)$, and $T$ is a Calder\'{o}n-Zygmund operator.

In this section, we recall the definitions appearing in \cite{HLO}. 

A function $f:[0,\infty ) \to [0,\infty)$ is a Young function if $f$ is continuous, convex, and strictly increasing with
\[
	f(0)=0,  \quad \lim_{t \to \infty} \frac{f(t)}{t} = \infty.
\]
For a Young function $f$, we define the complementary Young function $\overline{f}$ by
\[
	\overline{f}(t) = \sup_{s > 0} \{ st - f(s) \}, \quad  t \ge 0.
\]
Also, for a Young function $A$ and a cube $Q \subset \mathbb R^n$, the Luxemburg norm is given by
\[
	\langle |f| \rangle_{A,Q} := \inf \left\{ \lambda > 0: \frac{1}{|Q|} \int_Q A\left( \frac{|f|}{\lambda} \right) \le 1\right\}.
\]
If a function $f$ satisfies $\langle |f| \rangle_{A,Q} < \infty$ for every cube $Q$, we say $f \in L^A_{\rm loc}(\mathbb R^n)$. Also, define the $B_p$ class for $p>1$. The class $B_p$ is the set of all Young functions $A$ that satisfy
\[
	\int_1^{\infty} \frac{A(t)}{t^p} \frac{dt}{t} < \infty.
\]
To state the conjecture, we set the following quantities.

\begin{definition}[\cite{HLO}]
	Let $1 < p < \infty$. Let $A,B,C$ be functions which satisfies one of following conditions:
	\begin{itemize}
		\item $A,B,C$: power functions $| \cdot |^p$.
		\item $A,B,C$: Young functions with $\overline{B},\overline{C} \in B_p$ and $\overline{A} \in B_{p'}$ where $\frac{1}{p}+\frac{1}{p'}=1$.
	\end{itemize}
	For $a \in L^A_{\rm loc}(\mathbb R^n)$ and $b \in L^B_{\rm loc}(\mathbb R^n)$, we define $S_{A,B}(a,b)$ as
	\[
		S_{A,B}(a,b):= \sup_Q \langle |a-a_Q| \rangle_{A,Q} \langle |b-b_Q| \rangle_{B,Q}.
	\]
	Also, if $a^2,b^2 \in L^C_{\rm loc}(\mathbb R^n)$, then we set $T_C(a,b)$ as
	\[
		T_C(a,b):= \sup_Q \langle |a-a_Q| \cdot |b-b_Q| \rangle_{C,Q},
	\]
	where $f_R$ with $f \in L^1_{\rm loc}(\mathbb R^n)$ and a bounded set $R$ with $0<|R|<\infty$ means $f_R=\frac{1}{|R|} \int_R f(x)dx$. Here, the supremum is taken over all cubes $Q$ in $\mathbb R^n$ whose sides are parallel to the coordinate lines. 
\end{definition}

We solve the following conjecture in the negative.

\begin{conjecture}\label{HLO}
	Let functions $a,b$ satisfy $ab \in L^2_{\rm loc}(\mathbb R)$, and $a,b \in L^3_{\rm loc}(\mathbb R)$. We define the Hilbert transform $H$ as
	\[
		Hf(x):= p.v. \int_{\mathbb R} \frac{f(y)}{x-y}dy.
	\]
	Then, the $L^2$-boundedness of $[M_a,[M_b,H]]$ is equivalent to the existence of Young functions $A,B,C$ with $\overline{A}, \overline{B}, \overline{C} \in B_2$ such that $S_{A,B}(a,b) +T_C(a,b) < \infty$.
\end{conjecture}

The main result of this paper gives a negative answer to Conjecture 1.2. More precisely, we construct a pair of locally bounded functions $a,b$ for which the iterated commutator $[M_a,[M_b,H]]$ is bounded on $L^2(\mathbb{R})$, whereas the joint oscillation condition fails for every admissible choice of Young functions.

\begin{theorem}\label{main}
	For each $j \in \mathbb N$, let $E_j := [10^j, 10^j+1]$, $F_j := [10^j+2, 10^j+2+4^{-j}]$, $E := \cup_{j=1}^{\infty} E_j$, $F := \cup_{j=1}^{\infty} F_j$. Define functions $a,b$ as
	\[
		a(x):=\sum_{j=1}^{\infty} \chi_{E_j}(x), \quad b(x) := \sum_{j=1}^{\infty} 2^j \chi_{F_j}(x).
	\]
	Then, the following assertions hold.
	\begin{itemize}
		\item[1.] The iterated commutator $[M_a, [M_b,H]]$ is bounded on $L^2(\mathbb R)$.
		\item[2.] For every Young function $C$ satisfying $\overline C\in B_2$, we have
		\[
			T_C(a,b)=\infty \footnote{Using same way for the Young function $B$, we can also show $S_{A,B}(a,b) = \infty$.}.
		\]
	\end{itemize}
	In particular, Conjecture \ref{HLO} is false.
\end{theorem}

The characterization of the boundedness of commutators in terms of their symbols is a classical problem in harmonic analysis. In particular, R.~R. Coifman, R. Rochberg and G.~L. Weiss \cite{CRW} characterized BMO in terms of the boundedness of commutators of the Riesz transforms. The BMO condition is given by the following:
\[
	\|a\|_* := \sup_Q \frac{1}{|Q|} \int_Q | a(x) - a_Q | dx < \infty.
\]
On the other hand, the BMO condition is too strong for boundedness of iterated commutators $[M_a,[M_b,T]]$ on $L^p$ spaces. Of course, the BMO condition is a sufficient condition. It was proved by R.~R. Coifman, R. Rochberg and G.~L. Weiss \cite{CRW} for the same symbol, which can be applied to different symbols. The weighted case was obtained by C. P\'{e}rez and R. Trujillo-Gonz\'{a}lez in \cite{PT}. In 2020, T.~P. Hyt\"onen, K. Li and T. Oikari provided the joint oscillation conditions involving $L^p$-averages and obtained the following two-sided estimates. They established
\[
	S_{|\cdot|^2,|\cdot|^2}(a,b) + T_{|\cdot|^2}(a,b) \lesssim \| [M_a, [M_b, H]] \|_{L^2 \to L^2} \lesssim_\varepsilon S_{|\cdot|^{2+\varepsilon},|\cdot|^{2+\varepsilon}}(a,b) + T_{|\cdot|^{2+\varepsilon}}(a,b)
\]  
for every $\varepsilon > 0$, under appropriate local integrability assumptions on the symbols. In order to bridge the gap between these necessary and sufficient conditions, they introduced joint oscillation conditions involving Young functions and formulated  Conjecture \ref{HLO}.

In this paper, we use the symbol ``$A \lesssim B$'' when there exists a constant $C > 0$ independent of $A,B$ which satisfies $A \le CB$. We write $A \sim B$ when $A \lesssim B$ and $B \lesssim A$ hold true. If the constant $C$ depends on $D$, we write $A \lesssim_D B$.

\section{A Lemma for the proof}
In the main theorem, we use the following Lemma. 
\begin{lemma}\label{lem}
	Suppose that $C$ is a Young function such that $\overline{C} \in B_2$. Then,
	\[
		\lim_{t \to \infty} \frac{\overline{C}(t)}{t^2}=0, \quad \lim_{t \to \infty} \frac{C(t)}{t^2} = \infty.
	\]
\end{lemma}

\begin{proof}
	Since $\overline{C} \in B_2$, we find that $\lim_{N \to \infty} \int_N^{\infty} \frac{\overline{C}(t)}{t^2} \frac{dt}{t} =0$. Let $N > 1$ be arbitrary. The positivity and 
monotonicity of Young functions give us
	\begin{align*}
		\int_N^{\infty} \frac{\overline{C}(t)}{t^2} \frac{dt}{t}
		\ge \overline{C}(N) \int_N^{\infty} \frac{1}{t^3} dt
		= \frac{\overline{C}(N)}{2N^2}.
	\end{align*}
	This inequality means 
	\[
		\lim_{t \to \infty} \frac{\overline{C}(t)}{t^2}=0.
	\]
	For all $k>0$, we obtain
	\begin{align*}
		kt^2 \le C(t) + \overline{C}(kt) 
		\iff k \le \frac{C(t)}{t^2} + \frac{\overline{C}(kt)}{(kt)^2}k^2
	\end{align*}
	by Young's inequality. Taking the liminf as $t \to \infty$, we get
	\[
		\liminf_{t \to \infty} \frac{C(t)}{t^2} \ge k.
	\]
	Since $k$ is arbitrary, this inequality means 
	\[
		\lim_{t \to \infty} \frac{C(t)}{t^2} = \infty.
	\]
\end{proof}

\section{Proof of Theorem \ref{main}}
\begin{proof}
First, we will show that $[M_a, [M_b, H]]$ is bounded on $L^2(\mathbb R)$. The setting of $a,b$ gives us $[M_a, [M_b, H]]= -M_aHM_b - M_bHM_a$. So, it is enough to show that  $M_bHM_a$ is bounded on $L^2(\mathbb R)$ since $(M_aHM_b)^* = -M_bHM_a$ at least formally.

Take $f \in L^2$ arbitrarily. Then, we have
\begin{align*}
	&|M_bHM_af(x)|\\
	=&|b(x) \int_{\mathbb R} \frac{a(y)f(y)}{x-y}dy|\\
	\le& \sum_{j=1}^{\infty} 2^j \chi_{F_j}(x) \sum_{k=1}^{\infty} \int_{E_k} \frac{|f(y)|}{|x-y|}dy\\
	=& \sum_{j=1}^{\infty} 2^j \chi_{F_j}(x) \int_{E_j} \frac{|f(y)|}{|x-y|}dy+\sum_{j=1}^{\infty} 2^j \chi_{F_j}(x) \sum_{k \ne j} \int_{E_k} \frac{|f(y)|}{|x-y|}dy\\
	=:& I + J.
\end{align*}
Since $\frac{1}{|x-y|} \le 1$, we obtain
\begin{align*}
	\| I \|_{L^2}^2
	\le& \int_{\mathbb R} \left\{ \sum_{j=1}^{\infty} 2^j \chi_{F_j}(x) \int_{E_j} |f(y)|dy \right\}^2 dx\\
	=& \sum_{j=1}^{\infty} \int_{F_j} 4^j \left( \int_{E_j} |f(y)| dy \right)^2 dx\\
	=& \sum_{j=1}^{\infty}  \left( \int_{E_j} |f(y)| dy \right)^2\\
	\le& \sum_{j=1}^{\infty} \| \chi_{E_j}f \|_{L^2}^2\\
	\le& \| f \|_{L^2}^2.
\end{align*}
Before estimating the $L^2$-norm of $J$, we estimate the sum over $k$ in $J$. If $x \in F_j, y \in E_k$ with $k \ne j$, $|x-y| \ge \frac12 10^{\max(k,j)}$ holds. This inequality yields
\begin{align*}
	&\sum_{k \ne j} \int_{E_k} \frac{|f(y)|}{|x-y|}dy\\
	\le& \sum_{k \ne j} \int_{E_k} \frac{2}{10^{\max(k,j)}} |f(y)| dy\\
	\le& \sum_{k \ne j} \frac{2}{10^{\max(k,j)}} \left( \int_{E_k} |f(y)|^2 dy \right)^{\frac12}\\
	\le& 2\left( \sum_{k=1}^{j-1} \frac{1}{10^j} + \sum_{k=j+1}^{\infty} \frac{1}{10^k} \right) \|f\|_{L^2(\mathbb R)}\\
        	=& 2\left( \frac{(j-1)}{10^j} + \frac{ \frac{1}{10^{j+1}} }{1-\frac{1}{10} } \right) \|f\|_{L^2(\mathbb R)}\\
	\lesssim& \frac{j}{10^j} \|f\|_{L^2(\mathbb R)}.
\end{align*}
Using this estimate, we obtain the following $L^2$ boundedness of $J$:
 \begin{align*}
 	\| J \|_{L^2}^2
	\lesssim& \left\| \sum_{j=1}^{\infty} 2^j \chi_{F_j} \frac{j}{10^j} \|f\|_{L^2(\mathbb R)} \right\|_{L^2}^2\\
	=& \sum_{j=1}^{\infty} \left\| 2^j \chi_{F_j} \frac{j}{10^j} \|f\|_{L^2(\mathbb R)} \right\|_{L^2}^2\\
	=& \|f\|_{L^2(\mathbb R)}^2 \sum_{j=1}^{\infty} ( \frac{j}{5^j} )^2 4^{-j}\\
	\lesssim& \|f\|_{L^2(\mathbb R)}^2.
 \end{align*}
 These estimates for $I$ and $J$ immediately give us the $L^2$ boundedness of $[M_a, [M_b, H]]$.

Next, we will prove $T_C(a,b) = \infty$ for all Young functions $C$ with $\overline{C} \in B_2$. Define $I_j = [10^j, 10^j + 3]$ for $j \in \mathbb N$. Then, a simple computation gives us $a_{I_j}=\frac13$ and $b_{I_j}=\frac13 \cdot 4^{-j} \cdot 2^j = \frac{2^{-j}}{3}$. If $x \in F_j$, we get
\begin{align*}
	&|(a(x)-a_{I_j})(b(x)-b_{I_j})|\\
	=& |a_{I_j}| \cdot |b(x)-b_{I_j}|\\
	=& \frac13 (2^j - \frac{2^{-j}}{3})\\
	\ge& \frac{2^j}{4}.
\end{align*}
Fix $\lambda > 0$. By the monotonicity of $C$, we obtain
\begin{align*}
	&\frac{1}{|I_j|} \int_{I_j} C\left(\frac{|(a(x)-a_{I_j})(b(x)-b_{I_j})|}{\lambda}\right)dx\\
	\ge& \frac{1}{|I_j|} \int_{F_j} C\left( \frac{2^j}{4\lambda} \right)dx\\
	=& \frac{4^{-j}}{3} C\left( \frac{2^j}{4\lambda} \right)\\
	=& \frac{1}{48 {\lambda}^2} \frac{C\left( \frac{2^j}{4\lambda} \right)}{\left( \frac{2^j}{4\lambda} \right)^2}
	\to \infty \quad (j \to \infty).
\end{align*}
In the last limit, we used Lemma \ref{lem}. Since $\lambda>0$ was arbitrary, we conclude that $T_C(a,b)=\infty$. This completes the proof of the main theorem.

\end{proof}

\section{Acknowledgement}
The author thank Seiya Suzuki, Haruki Shibutani, Ren Masuda, Prof. Toru Nogayama and Prof. Yoshihiro Sawano for kind reading and finding mistakes. In particular, Prof. Yoshihiro Sawano found the critical mistake in Lemma \ref{lem}. 

\section{Use of AI}

The author used ChatGPT (OpenAI) to explore possible
constructions of counterexamples and to improve
the English presentation of the manuscript.
The author independently verified all mathematical
arguments and takes full responsibility for the
content of this paper.

\end{document}